\documentclass[reqno,11pt]{amsart}

\usepackage{amsthm}
\usepackage{amssymb}
\usepackage{graphicx}			
\usepackage{appendix}
\usepackage{mathrsfs}

\usepackage{paralist}
\usepackage{color}

\usepackage{hyperref}
\usepackage{enumitem}
\usepackage{mathtools}

\usepackage[T1]{fontenc}
\usepackage{lmodern}
\usepackage{amsmath,amssymb,amsthm}
\newtheorem{theorem}{Theorem}
\newtheorem{lemma}[theorem]{Lemma}
\newtheorem{corollary}[theorem]{Corollary}
\theoremstyle{definition}
\newtheorem{definition}[theorem]{Definition}
\theoremstyle{remark}
\newtheorem{remark}[theorem]{Remark}

\newcommand{\dd}{\mathrm d}

\usepackage[nodayofweek, level]{datetime}

\title[A Hopf--Rinow-type theorem for globally hyperbolic spacetimes]{A Hopf--Rinow-type theorem \\ for globally hyperbolic spacetimes}
\author[Lena Heidenreich]{Lena Heidenreich}
\address[Lena Heidenreich]{Ludwig-Maximilians-Universit\"at M\"unchen, Mathematisches Institut\newline\indent Theresienstr. 39, 80333 München, Germany}
\email{lena.heidenreich@campus.lmu.de}

\author[Christian Lange]{Christian Lange}
\address[Christian Lange ]{Ludwig-Maximilians-Universit\"at M\"unchen, Mathematisches Institut\newline\indent Theresienstr. 39, 80333 München, Germany}
\email{lange@math.lmu.de}



\date{\today}

\begin{document}

\begin{abstract}
Using a first-variation argument, we prove that in a smooth globally hyperbolic spacetime with Lorentzian distance $d$ the sets $K^+_B(p,q)=J^+(q)\cap\{x \mid d(p,x)\le B\}$, with $p\ll q$ and $B\ge 0$, are compact if and only if every future timelike ray, that is, every future inextendible maximizing timelike geodesic, has infinite length. Consequently, finite compactness in the sense of Busemann holds if and only if all future and past timelike rays have infinite length. This yields a Hopf--Rinow-type theorem for globally hyperbolic spacetimes in which geodesic completeness is replaced by timelike ray completeness, just as it can be replaced by ray completeness in the Riemannian case. In particular, timelike geodesic completeness implies finite compactness, which removes the assumption of null geodesic completeness from a result of Beem. Together with an example of Geroch, this shows that timelike geodesic completeness is strictly stronger than finite compactness and four other conditions, all of which are equivalent, as shown by Beem and in recent work.
\end{abstract}
\maketitle

\section{Introduction}

The Hopf--Rinow theorem states that for a Riemannian manifold, geodesic completeness, metric completeness and compactness of closed balls are equivalent, and that then any two points are joined by a minimizing geodesic \cite{hopf,myers}. None of this carries over directly to Lorentzian geometry \cite{MuSa14}. The Lorentzian distance is not a metric, and timelike, null and spacelike geodesic completeness are mutually logically independent \cite{kundt,geroch}, see also \cite{bee}. Unlike compact Riemannian manifolds, compact Lorentzian manifolds can be geodesically incomplete, as the Clifton--Pohl torus shows \cite[p.~193]{oneill}. Already in Minkowski spacetime, the set of points in the causal future of $p$ at Lorentzian distance at most $B$ from $p$ is not compact, since it contains the future null cone of $p$. By the theorem of Avez and Seifert \cite{Av63,seifert}, the existence of maximizing geodesics between causally related points is instead ensured by global hyperbolicity, that is, strong causality together with compactness of all causal diamonds (see \cite{BS07,HM19} for weaker formulations). Unlike compactness of closed balls, however, global hyperbolicity neither implies nor follows from geodesic completeness. For instance, the universal cover of anti-de Sitter space is geodesically complete but not globally hyperbolic \cite[p.~199]{bee}.

Still, some relations between compactness and completeness survive in modified form. Busemann \cite{busemann} introduced, in his theory of timelike spaces, analogues of the Heine--Borel property and of metric completeness, now known as finite compactness and timelike Cauchy completeness, and showed that the former implies the latter. Beem adapted these notions to spacetimes and proved the converse in the globally hyperbolic case, together with the equivalence to Condition~A. The latter requires that for $p\ll q$ the Lorentzian distance from $p$ diverges along every future inextendible causal geodesic starting at $q$, and analogously in the past \cite[Theorem~5]{beem}. Using a lemma of Seifert, which asserts the statement of Condition A for future inextendible null geodesics \cite[Lemma~9]{seifert}, he concluded that causal geodesic completeness implies Condition~A, and hence finite compactness and timelike Cauchy completeness \cite[Corollary~6]{beem}. More recently, Takahashi \cite{takahashi} extended Beem's framework to Lorentzian length spaces and metrics of low regularity, and Lange and Peteranderl \cite{lange} introduced two further conditions: Condition~A$^*$, in which the causal geodesics in Condition~A are replaced by arbitrary inextendible causal curves, and Condition~B, which requires that the distance $d(\gamma(t_0),\gamma(t))$ diverges along every future inextendible timelike curve $\gamma$, and analogously in the past. They established a hierarchy of implications between these conditions in several synthetic frameworks. In the smooth globally hyperbolic setting all five conditions are equivalent.

As observed by Cohn-Vossen \cite{CV36}, geodesic completeness may be replaced in the Riemannian Hopf--Rinow theorem by \emph{ray completeness}, the requirement that every inextendible minimizing unit-speed geodesic has infinite length. Our main result, Theorem~\ref{thm:rays} below, shows that this version of the Hopf--Rinow theorem survives in globally hyperbolic spacetimes: There, finite compactness is equivalent to completeness of timelike rays. 

Throughout, $(M,g)$ is a globally hyperbolic spacetime, that is, a connected, time-oriented, globally hyperbolic smooth Lorentzian manifold of signature $(-,+,\ldots,+)$ and dimension $n\ge2$, and $d$ denotes its induced Lorentzian distance. We use the standard definitions of causality theory as in \cite{bee,oneill}. In particular, $\ll $ and $\le $ denote the chronological and causal relation on $M$, and
\[
J^+(q)=\{x\in M: q\le x\},\qquad I^+(q)=\{x\in M: q\ll x\}
\]
are the causal, respectively chronological, future of a point $q\in M$.
A future-directed causal curve $\gamma:[a,b)\to M$, $b\le\infty$, is \emph{future inextendible} if $\gamma(s)$ does not converge in $M$ as $s\to b$, that is, if it has no future endpoint. Past notions are defined analogously.

For $p\ll q$ and finite $B\ge0$ we write
\[
K^+_B(p,q):=J^+(q)\cap\{x\in M:d(p,x)\le B\},\quad K^-_B(p,q):=J^-(p)\cap\{x\in M:d(x,q)\le B\}.
\]
By \cite[Lemma~1]{beem}, $(M,g)$ is finitely compact if and only if all sets $K^+_B(p,q)$ and $K^-_B(p,q)$ are compact. These sets thus play the role of the closed balls in the Heine--Borel property.

We use the following Lorentzian counterpart of ray completeness.

\begin{definition}\label{def:ray}
A \emph{future timelike ray} is a future-directed, future inextendible, maximizing unit-speed timelike geodesic $\gamma:[0,L)\to M$, $0<L\le\infty$. We call it \emph{future complete} if $L=\infty$, equivalently if it has infinite length, and \emph{future incomplete} otherwise. We call $(M,g)$ \emph{future timelike ray complete} if every future timelike ray is future complete and \emph{timelike ray complete} if it is both future and past timelike ray complete, where past notions are defined analogously.
\end{definition}

Our main result is the following.

\begin{theorem}\label{thm:rays}
For a globally hyperbolic spacetime $(M,g)$, the following are equivalent:
\begin{enumerate}
\item[(i)] $(M,g)$ is future finitely compact, that is, $K^+_B(p,q)$ is compact for all $p,q\in M$ with $p\ll q$ and all finite $B\ge0$.
\item[(ii)] $(M,g)$ is future timelike ray complete, that is, every future timelike ray has infinite length.
\end{enumerate}
\end{theorem}

Past finite compactness and past timelike ray completeness are defined analogously, using the sets $K^-_B(p,q)$ and past timelike rays. By \cite[Lemma~1]{beem}, $(M,g)$ is finitely compact if and only if it is future and past finitely compact. Combining Theorem~\ref{thm:rays} and its time reverse with the results of \cite{beem,lange}, we obtain the following Hopf--Rinow-type statement.

\begin{corollary}\label{cor:hopfrinow}
For a globally hyperbolic spacetime $(M,g)$, the following are equivalent:
\begin{enumerate}
\item[(a)] $(M,g)$ is finitely compact.
\item[(b)] $(M,g)$ is timelike Cauchy complete in the sense of \cite{beem}.
\item[(c)] $(M,g)$ is timelike ray complete.
\end{enumerate}
In particular, $(M,g)$ satisfies (a)--(c) if it is timelike geodesically complete.
\end{corollary}

\begin{proof}
The equivalence (a)$\Leftrightarrow$(b) is \cite[Theorem~5]{beem}, and (a)$\Leftrightarrow$(c) follows from Theorem~\ref{thm:rays} and its time reverse, together with \cite[Lemma~1]{beem}. Timelike geodesic completeness trivially implies (c) because every timelike ray is a timelike geodesic. 
\end{proof}

By \cite[Theorem~5]{beem} and \cite[Theorem~1.2]{lange}, conditions (a)--(c) are moreover equivalent to Conditions~A, A$^*$ and~B. In fact, the proofs show that the equivalences hold separately for the future and past parts of these conditions. In particular, the assumption of null geodesic completeness in \cite[Corollary~6]{beem} can be dropped.

The converse of the last statement in Corollary~\ref{cor:hopfrinow} is false. An example of Geroch \cite{geroch} is globally hyperbolic and finitely compact, but timelike geodesically incomplete \cite[p.~344]{beem}. Thus, unlike in the Riemannian case, timelike ray completeness cannot be replaced by timelike geodesic completeness in Corollary~\ref{cor:hopfrinow}.

A useful feature of finite compactness is its invariance under bounded conformal changes: if $\hat g=\Omega^2g$ with $a\le\Omega\le b$ for constants $0<a\le b$, then $g$ and $\hat g$ have the same causal relations and $a\,d\le\hat d\le b\,d$. Hence $\hat K^\pm_B(p,q)\subset K^\pm_{B/a}(p,q)$ and $K^\pm_B(p,q)\subset\hat K^\pm_{bB}(p,q)$, and all these sets are closed. By Theorem~\ref{thm:rays}, timelike ray completeness is therefore invariant as well, although such changes do not preserve timelike geodesics.

In Lorentzian geometry, timelike geodesic completeness may enter a proof only through completeness of inextendible maximizing timelike geodesics. Theorem~\ref{thm:rays} then allows one to replace it by finite compactness, a condition that does not refer to geodesics.  Depending on the context, this could lead to weaker completeness assumptions or stronger incompleteness conclusions.

Two recent works motivated by Bartnik's splitting conjecture illustrate the possibility of weakening completeness assumptions. Minguzzi uses timelike geodesic completeness to establish the Cauchy property of the level sets of the Lorentzian distance from a compact Cauchy hypersurface, observing that completeness of the corresponding hypersurface rays suffices \cite[Remark~2.5]{Mi26}. These level sets are Cauchy hypersurfaces already under Condition~B, without spatial compactness \cite[Lemma~5.18]{lange}. Takahashi also uses these level sets in his study of the space of Cauchy hypersurfaces equipped with the Hausdorff-type metric $d_J$ introduced in \cite{lange}. Assuming timelike geodesic completeness and spatial compactness, he proves, among other things, properness and geodesicity of this space \cite{takahashi_bartnik}. These properties hold under finite compactness and spatial compactness \cite[Theorem~1.1]{lange}, while completeness of the space holds even without spatial compactness.

These observations motivate a systematic investigation of the role of finite compactness in Lorentzian geometry, both as a weaker completeness assumption and, through its failure, as a stronger incompleteness conclusion.

\subsection*{Geometric idea and proof sketch}

The implication from (i) to (ii) in Theorem~\ref{thm:rays} follows by a standard argument: an incomplete future timelike ray has no endpoint but stays in a set $K^+_B(p,q)$, which therefore cannot be compact; see Subsection~\ref{sub:easy_implication}.

For the reverse implication, consider first the Riemannian analogue: ray completeness implies compactness of closed balls. Suppose closed balls around $p$ are compact only up to some radius $r_0<\infty$. Then the closure of $B_{r_0}(p)$ is not compact, since otherwise slightly larger closed balls would be compact as well, so there is a sequence $(x_n)$ in $B_{r_0}(p)$ without convergent subsequence. The points $x_n$ are joined to $p$ by minimizing geodesics, and their unit initial vectors subconverge on the compact unit sphere. The limiting geodesic is minimizing on $[0,r_0)$. Either it is defined at length $r_0$, and then the $x_n$ converge along a subsequence, which is excluded, or it ceases to exist at $r_0$, and is then an incomplete ray.

In the Lorentzian setting, maximizers are provided by global hyperbolicity, but the unit hyperboloid in each tangent space is not compact. Compactness of $K_B^\pm$ is instead recovered through a bound on the inner product $E=-g(T,V)$ of a future-directed unit timelike vector $V$ relative to a reference future-directed unit timelike vector $T$. 
A bound on $E$ cuts out a compact portion of the future unit hyperboloid in the tangent space. Physically, $E$ is the energy per unit rest mass of a particle with velocity $V$ as measured by the observer $T$. Indeed, with respect to the local rest frame of $T$, a particle with mass $m$ and four-momentum $p=mV=(E_0,\mathbf{p})$ satisfies $E_0/m=-g(T,p)/m=-g(T, V)=E$. For simplicity, we refer to $E$ as the energy in the following.

The timelike separation $p\ll q$ allows us to vary the starting event along a fixed unit-speed timelike curve $\alpha$ from $p$ to $q$. The time separation $d(\alpha(t),x)$ to a point $x$ need not be differentiable in $t$, for instance at cut points, but a local first variation argument shows that it decreases from the left at least at the rate 
given by the energy, relative to $\dot\alpha(t)$, of any unit-speed maximizer from $\alpha(t)$ to $x$. Since this time separation is bounded by $B$ for $x\in K^+_B(p,q)$, it cannot decrease fast along a whole subinterval of $\alpha$. Maximizing $d(\alpha(t),x)+Rt$ over the subinterval, as in the proof of the mean value theorem, for a constant $R$ depending only on $B$ and the length of the subinterval, then yields a starting event from which every maximizer to $x$ has energy at most $R$. This provides a family of maximizing unit-speed timelike geodesics starting on $\alpha$, one ending at each point of $K^+_B(p,q)$, with uniformly bounded energy.

In the timelike geodesically complete case, this together with closedness of the sets $K^+_B(p,q)$ and continuity of the exponential map already completes the proof. Under condition (ii) we additionally have to make sure that limits of initial data stay in the domain of the exponential map. As in the Riemannian case, either the limiting geodesic is defined at the limiting length, so that the limiting data lie in this domain and the endpoints converge by continuity, or it ceases to exist before, and is then an incomplete timelike ray. Condition (ii) excludes the second alternative.

\section{Preliminaries and a one-sided first-variation lemma}\label{sec:lemma}
In this and the following section, we fix $p\ll q$, $p,q \in M$. We use the following standard consequences of global hyperbolicity \cite{bee}: $d$ is finite and continuous, $J^+(q)$ is closed, and chronologically related points are joined by a maximizing timelike geodesic. In particular, $K^+_B(p,q)$ is closed. We also recall that every point of a smooth Lorentzian manifold has a \emph{convex} neighbourhood, i.e.\ an open set $U$ that is a normal neighbourhood of each of its points \cite[Proposition~5.7]{oneill}. In particular, any two points of $U$ are joined by a unique geodesic segment in $U$.

Since $p\ll q$, we may fix a smooth future-directed unit-speed timelike curve $\alpha:[0,a]\to M$ from $p$ to $q$ with $a>0$. For $x\in J^+(q)$ we put
\[
 f_x(t):=d(\alpha(t),x),\qquad 0\le t\le a.
\]
This function is continuous, since $d$ and $\alpha$ are. Because $\alpha$ has unit speed, $d(\alpha(t_1),\alpha(t_2))\ge t_2-t_1$, and since $\alpha(t_2)\le q\le x$ the reverse triangle inequality gives, for $0\le t_1<t_2\le a$,
\begin{equation}\label{eq:monotone}
 f_x(t_1)\ge (t_2-t_1)+f_x(t_2).
\end{equation}
In particular $f_x$ is non-negative and nonincreasing on $[0, a]$. If $x\in K^+_B(p,q)$, then
\begin{equation}\label{eq:bound}
 0\le f_x(t)\le f_x(0)-t\le B\qquad
\end{equation}
for $0\le t\le a$. Moreover, $f_x(t)>0$ for $t<a$ because $\alpha$ is timelike everywhere.

\begin{lemma}\label{lem:variation}
Let $x\in J^+(q)$ and $t\in(0,a)$. Let $\sigma:[0,\ell]\to M$ be any future-directed unit-speed maximizing timelike geodesic from $\alpha(t)$ to $x$, where $\ell=f_x(t)$. Then there are $\delta>0$ and a smooth function $\varphi$ on $(-\delta,\delta)$ such that
\[
 f_x(t+h)\ge\varphi(h)\quad(|h|<\delta),\qquad \varphi(0)=f_x(t),\qquad
 \varphi'(0)=g(\dot\alpha(t),\dot\sigma(0)).
\]
\end{lemma}
\begin{proof}
We choose $0<\varepsilon<\ell$ so small that the initial segment $\sigma|_{[0,\varepsilon]}$ is contained in a convex neighbourhood $U$ of $\alpha(t)$ and put $r=\sigma(\varepsilon)$. Since $\alpha(t)\ll r$ within $U$ and since the chronological past of $r$ in $U$ is open, there is some $\delta>0$ such that $\alpha(t+h)\in U$ and $\alpha(t+h)\ll r$ within $U$ for $|h|<\delta$. For $y,z\in U$ with $y\ll z$ within $U$, let $d_U(y,z)$ denote the length of the unique geodesic segment in $U$ from $y$ to $z$. It is smooth on chronologically related pairs in $U$ by \cite[Lemma~5.9]{oneill}, and $d_U\le d$ there. We set
\[
 \varphi(h):=d_U(\alpha(t+h),r)+d(r,x).
\]
By the reverse triangle inequality, $f_x(t+h)\ge d(\alpha(t+h),r)+d(r,x)\ge\varphi(h)$. Since at $h=0$ the unique geodesic in $U$ from $\alpha(t)$ to $r$ is $\sigma|_{[0,\varepsilon]}$, and $\sigma|_{[\varepsilon, \ell]}$ is maximizing as a subsegment of a maximizer, we have $\varphi(0)=\varepsilon+(\ell-\varepsilon)=f_x(t)$. 

The smooth variation $\Gamma:(-\delta, \delta)\times [0, \varepsilon]\to U$, defined by   $\Gamma(h, s)= \exp_{\alpha(t+h)}(sW_h)$ with $W_h=\exp^{-1}_{\alpha(t+h)}(r)/\varepsilon$, through the unique geodesic segments in $U$ from $\alpha(t+h)$ to $r$, has a variation vector field $V$ satisfying $V(0)=\dot\alpha(t)$ and $V(\varepsilon)=0$. Since $\sigma$ is a unit-speed timelike geodesic, the first variation formula \cite[Proposition~10.2]{oneill} gives
\[
 \varphi'(0)=\left.\frac{\dd}{\dd h}\right|_{h=0}d_U(\alpha(t+h),r)
 =\left.\frac{\dd }{\dd h}\right|_{h=0} L(\Gamma (h ,\cdot ))=g(\dot\alpha(t),\dot\sigma(0)).
\]
\end{proof}

We write $E=-g(\dot\alpha(t),\dot\sigma(0))$ for the energy of $\sigma$ relative to the unit timelike observer $\dot\alpha(t)$. By the reverse Cauchy--Schwarz inequality, $E\ge1$.

\section{Proof of the theorem}
\subsection{Timelike ray completeness implies finite compactness}
Now, we are ready to prove our main theorem. 
\begin{proof}[Proof of (ii)$\Rightarrow$(i) in Theorem~\ref{thm:rays}]
Let $p\ll q$, $B\ge0$, and let $\alpha$ be as in Section~\ref{sec:lemma}. We fix a closed interval $[c,e]\subset(0,a)$ with $c<e$, and choose a finite constant
\[
 R>\max\{1,B/(e-c)\}.
\]
First, we provide a family of maximizing unit-speed timelike geodesics starting on $\alpha((c,e])$ and reaching every point in $K_B^+(p,q)$ with energy uniformly bounded by $R$. Let $x\in K^+_B(p,q)$ and consider the continuous function
\[
 F_x(t)=f_x(t)+Rt,\qquad t\in[c,e].
\]
Since $F_x$ is defined on a compact set, it reaches its maximum at some $t_x\in [c, e]$. By~\eqref{eq:bound},
\[
 F_x(e)-F_x(c)=R(e-c)-\bigl(f_x(c)-f_x(e)\bigr)
 \ge R(e-c)-B>0,
\]
we have $t_x\neq c$, and so $t_x \in (c,e]$. Since $t_x<a$, we have $\alpha(t_x)\ll q$ and hence, by definition of $K^+_B$, $\alpha(t_x)\ll x$. Let $\sigma$ be a unit-speed maximizing timelike geodesic from $\alpha(t_x)$ to $x$, of length $\ell=f_x(t_x)\le B$. By Lemma~\ref{lem:variation}, $f_x$ has a smooth lower support function $\varphi$ at $t_x$, i.e.\ $f_x(t_x+h)\ge\varphi(h)$ for small $|h|$, with $\varphi(0)=f_x(t_x)$ and $\varphi'(0)=g(\dot\alpha(t_x),\dot\sigma(0))$. For sufficiently small $h>0$, maximality of $F_x$ at $t_x$ together with the fact that $f_x(t_x-h)\geq \varphi(-h)$ gives
\[
 \varphi(-h)+R(t_x-h)\le F_x(t_x-h)
 \le F_x(t_x)=\varphi(0)+Rt_x.
\]
Rearranging and passing to the limit as $h\downarrow0$, we obtain
\[
 \varphi'(0)=\lim_{h\downarrow0}\frac{\varphi(0)-\varphi(-h)}{h}\ge -R,
 \qquad\text{that is,}\qquad
 -g(\dot\alpha(t_x),\dot\sigma(0))\le R.
\]
We now set
\[
 \mathcal U_R=\{(t,V)\mid t\in[c,e],\ V\in T_{\alpha(t)}M,\
 g(V,V)=-1,\ V\text{ future-directed},\
 -g(\dot\alpha(t),V)\le R\},
\]
and for $(t,V)\in\mathcal U_R$ we denote by $\gamma_{t,V}(s)=\exp_{\alpha(t)}(sV)$ the unit-speed timelike geodesic with initial velocity $V$, defined on its maximal future domain $[0,L_{t,V})$. By the above discussion, we can write every $x\in K^+_B(p,q)$ as $x=\gamma_{t,V}(\ell)$ with
\begin{equation}\label{eq:representation}
 (t,V)\in\mathcal U_R,\ 0<\ell\le B,\ \ell<L_{t,V},\ d(\alpha(t),\gamma_{t,V}(s))=s\ \text{for }0\le s\le\ell,
\end{equation}
namely with $t=t_x$, $V=\dot\sigma(0)$ and $\ell=f_x(t_x)$. The last property holds because subsegments of the maximizer $\sigma$ are maximizing.

Now we establish compactness of $K_B^+(p,q)$. To this end we first note that $\mathcal U_R$ is compact. Indeed, a smooth orthonormal frame along $\alpha|_{[c,e]}$ with timelike axis $\dot\alpha$ identifies it with the product of $[c,e]$ and the set of vectors $(E,\mathbf v)$ with $1\le E\le R$ and $|\mathbf v|^2=E^2-1$. The latter is compact as a closed bounded subset of the future unit timelike hyperboloid in Minkowski space.

Since the domain of the exponential map is open and the exponential map is continuous, $(t,V,s)\mapsto\gamma_{t,V}(s)$ is continuous on the set of $(t,V,s)$ with $(t,V)\in\mathcal U_R$ and $0\le s<L_{t,V}$, which is relatively open in $\mathcal U_R\times[0,\infty)$.

As $K^+_B(p,q)$ is closed, it suffices to show that every sequence $(x_n)$ in $K^+_B(p,q)$ has a convergent subsequence. We write $x_n=\gamma_n(\ell_n)$ with $\gamma_n=\gamma_{t_n,V_n}$ as in~\eqref{eq:representation}. Since $\mathcal U_R\times[0,B]$ is compact, after passing to a subsequence $(t_n,V_n,\ell_n)\to(t,V,\ell)\in\mathcal U_R\times[0,B]$. We set $\gamma=\gamma_{t,V}$, $L=L_{t,V}$, and claim that $\ell <L$, that is, the limiting curve $\gamma$ is defined at time $\ell$.

Suppose $\ell\geq L$. For every $s\in[0,L)$ we have $s<\ell_n$ for large $n$, so $d(\alpha(t_n),\gamma_n(s))=s$, and continuity of the geodesic flow and of $d$ gives $d(\alpha(t),\gamma(s))=s$. By the reverse triangle inequality, $d(\gamma(s_1),\gamma(s_2))=s_2-s_1$ for all $0\le s_1<s_2<L$, so $\gamma$ is maximizing. Since $\gamma$ is defined on its maximal future domain and $L\le B<\infty$, it is future inextendible by \cite[Lemma~5.8]{oneill}. Thus $\gamma$ is a future-incomplete future timelike ray, which is excluded by (ii).

Hence $\ell<L$, and by continuity $x_n=\gamma_n(\ell_n)\to\gamma(\ell)$.
\end{proof}

\begin{remark}
Under future timelike geodesic completeness, the proof of compactness of $K^+_B(p,q)$ simplifies: the map $(t,V,\ell)\mapsto\exp_{\alpha(t)}(\ell V)$ is then defined and continuous on the compact set $\mathcal U_R\times[0,B]$, so $K^+_B(p,q)$, which lies in its image by~\eqref{eq:representation}, is a closed subset of a compact set.
\end{remark}

\subsection{Finite compactness implies timelike ray completeness}\label{sub:easy_implication}
\begin{proof}[Proof of (i)$\Rightarrow$(ii) in Theorem~\ref{thm:rays}]
Suppose $\gamma:[0,L)\to M$ is a future-incomplete future timelike ray with $L<\infty$. We fix $\delta\in(0,L)$ and put $p=\gamma(0)$, $q=\gamma(\delta)$. Then $p\ll q$. For $s\in[\delta,L)$ we have $\gamma(s)\in J^+(q)$ and $d(p,\gamma(s))=s<L$, so the tail $\gamma([\delta,L))$ lies in $K^+_L(p,q)$. If $K^+_L(p,q)$ were compact, the future inextendible causal curve $\gamma$ would be contained in a compact set, which is impossible in a strongly causal, in particular in a globally hyperbolic, spacetime \cite[Lemma~14.13]{oneill}. Hence $K^+_L(p,q)$ is not compact, contradicting (i).
\end{proof}

\subsection*{Acknowledgements} We thank Stefan Suhr and Keita Takahashi for helpful correspondence on the subject and Jonas Peteranderl for useful comments on a draft of this paper.

\subsection*{AI disclosure} The results of this paper were developed in interaction with ChatGPT (OpenAI) and Claude (Anthropic), after the first named author had obtained a proof that a timelike geodesically complete generalized Robertson--Walker spacetime over a complete Riemannian manifold is finitely compact in her bachelor thesis without the aid of AI. ChatGPT and Claude further assisted in drafting the manuscript. All content was checked by the authors, who take full responsibility for it.

\end{document}